\documentclass[reqno]{amsart}

\usepackage{textcomp}
\usepackage[dvipsnames]{xcolor}
\usepackage{amsmath,amsthm,amsfonts,amscd,latexsym}
\usepackage{graphicx,epsfig,flafter,longtable,mathtools,comment,makecell}
\IfFileExists{stmaryrd.sty}{\usepackage{stmaryrd}}{}
\usepackage{amssymb}
\IfFileExists{mathabx.sty}{\usepackage{mathabx}}{}
\usepackage{tikz,tikz-cd}
\usetikzlibrary{graphs,positioning,arrows,shapes.misc,decorations.pathmorphing,matrix}
\usepackage[position=top]{subfig}
\usepackage[all]{xy}
\usepackage{hyperref}
\providecommand{\doi}[1]{}
\renewcommand{\doi}[1]{\url{https://doi.org/#1}}

\hypersetup{
    colorlinks=true,
    linkcolor=blue,
    citecolor=blue,
    filecolor=blue,
    urlcolor=blue
}

\tikzset{
    >=stealth,
    every picture/.style={thick},
    graphs/every graph/.style={empty nodes},
}
\tikzstyle{vertex}=[
    draw,
    circle,
    fill=black,
    inner sep=1pt,
    minimum width=5pt,
]
\tikzstyle{printersafe}=[decoration={snake,amplitude=0pt}]

\calclayout

\newcommand{\Cl}{\operatorname{Cl}}

\newcommand{\rank}{\operatorname{rank}}
\newcommand{\dv}{\operatorname{div}}

\newcommand{\Spec}{\operatorname{Spec}}

\newcommand{\ord}{\operatorname{ord}}

\newcommand{\Cox}{\operatorname{Cox}}

\newcommand{\lcm}{\operatorname{lcm}}

\newcommand{\Aut}{\operatorname{Aut}}

\newcommand{\pp}{\mathbb{P}}

\newcommand{\qq}{\mathbb{Q}}
\newcommand{\zz}{\mathbb{Z}}

\newcommand{\rr}{\mathbb{R}}

\newcommand{\kk}{\mathbb{K}}

\newcommand{\G}{\mathbb{G}}
\newcommand{\TT}{\mathbb{T}}
\newcommand{\oo}{\mathcal{O}}

\def\O#1.{\mathcal{O}_{#1}}
\def\pr #1.{\mathbb{P}^{#1}}
\def\af #1.{\mathbb{A}^{#1}}
\def\ses#1.#2.#3.{0\to #1\to #2\to #3\to 0}
\def\xrar#1.{\xrightarrow{#1}}
\def\K#1.{K_{#1}}
\def\bA#1.{\mathbf{A}_{#1}}
\def\bM#1.{\mathbf{M}_{#1}}
\def\bL#1.{\mathbf{L}_{#1}}
\def\bB#1.{\mathbf{B}_{#1}}
\def\bK#1.{\mathbf{K}_{#1}}
\def\subs#1.{_{#1}}
\def\sups#1.{^{#1}}

\DeclareMathOperator{\Supp}{Supp}
\DeclareMathOperator{\coreg}{coreg}

\DeclareMathOperator{\lct}{lct}

\newtheorem{theorem}{Theorem}[section]
\newtheorem{lemma}[theorem]{Lemma}
\newtheorem{proposition}[theorem]{Proposition}
\newtheorem{corollary}[theorem]{Corollary}

\newtheorem{notation}[theorem]{Notation}
\newtheorem{definition}[theorem]{Definition}
\newtheorem{example}[theorem]{Example}

\newtheorem{question}[theorem]{Question}

\newtheorem{remark}[theorem]{Remark}

\theoremstyle{remark}

\numberwithin{equation}{section}

\begin{document}

\newif\ifshowcitekeys
\IfFileExists{bib.bib}{}{\IfFileExists{\jobname.bbl}{}{\showcitekeystrue}}
\ifshowcitekeys
  \RenewDocumentCommand{\cite}{o m}{\textup{[#2\IfValueT{#1}{, #1}]}}
\fi

\title[Optimal complements of Fano varieties]{Optimal complements of Fano varieties}
\author[J.~Moraga]{Joaqu\'in Moraga}
\address{UCLA Mathematics Department, Box 951555, Los Angeles, CA 90095-1555, USA}
\email{jmoraga@math.ucla.edu}


\begin{abstract}
We prove that the absolute complexity 
can replace the dimension 
in several boundedness results for Fano varieties.
In particular, we prove dimension independent versions of the boundedness of complements and establish that the absolute complexities of klt Fano varieties form a locally finite subset of $\qq_{\geq 0}$.
To this end, we introduce optimal complements and prove that their index and coregularity are bounded in terms of their absolute complexity. We further develop a toric reduction theorem of bounded relative dimension, with applications to the degree of irrationality and fundamental groups.
\end{abstract}

\maketitle

\vspace{-2em}
\setcounter{tocdepth}{1}
\tableofcontents

\section{Introduction}

Toric varieties are one of the most important classes of algebraic varieties. Their combinatorial nature allows us to understand them through the lens of fans and polytopes. It is then natural to measure how far a given variety is from being toric. 
The {\em absolute complexity} of a variety gives such an invariant. 
The complexity is an invariant $c(X,B)$ of a pair $(X,B)$ that compares the sum of the coefficients of $B$ with $\dim X + \dim_\qq\Cl_\qq(X)$. The absolute complexity is the infimum of the complexities of pairs $(X,B)$ with $B\sim_\rr -K_X$. 
Roughly speaking, the absolute complexity of $X$ seeks the Calabi--Yau pair $(X,B)$ for which the sum of the coefficients of $B$ is maximized.
The concept of complexity was introduced by Shokurov to detect the toricity of certain rational surfaces~\cite{Sho00}. In the case of Looijenga pairs, the complexity agrees with the charge as defined by Friedman and Miranda~\cite{FM83,Fri15}.
It was a folklore conjecture that any normal projective variety had nonnegative absolute complexity and that the value zero characterized toricity. There was a lot of work in this direction, including~\cite{Kol92,KM99,Pro01,Che,Yao13}.
The strategy to tackle this conjecture consisted of two main steps.
The first step was to use tools from the MMP to reduce to the case in which the ambient space is a Mori dream space. 
The second main step was to study the singularities of the Cox ring to deduce first that it was regular and then that it was a polynomial ring, and finally to apply~\cite{HK00}.
This conjecture was settled in the proper setting in~\cite{BMSZ18}, and a relative version was later proved in~\cite{MS21}. 

The complexity 
of log Calabi--Yau pairs has found several
applications in algebraic geometry.
Its nonnegativity has been used to study
minimal log discrepancies~\cite{Mor23}
and the Jordan property for local fundamental groups~\cite{BFMS22}.
On the other hand, the characterization of toric varieties using the complexity has appeared in the study of polarized endomorphisms~\cite{MZ19,MZ23,MYY24}, fundamental groups of log canonical singularities~\cite{FM23} and log Calabi--Yau surfaces~\cite{GLM23}, toricity in families of Fano varieties~\cite{JM26}, and Torelli-type theorems for log Calabi--Yau threefolds~\cite{Lut24}. More recently, the complexity has played an important role in the study of cluster type varieties~\cite{AFM26,AFMY26,MO26}, their degenerations~\cite{MZ25,MZ26}, and Fano compactifications of mutation algebras~\cite{EFMS25}. 
Birational variants of the complexity have been considered in~\cite{MM24,Mor24a,Mor24b,EFM26}.
Finally, Gagliardi, Hofscheier, and Pearson obtained a refinement of the generalized Mukai inequality for $\qq$-factorial spherical Fano varieties in terms of the absolute complexity~\cite{GHP25}.

The aim of this paper is to show some boundedness results in Fano geometry that depend only on the absolute complexity. 
In this direction, one of the most remarkable theorems is the boundedness of complements due to Birkar~\cite{Bir19}. 
There have been several results on the boundedness of complements based on this groundbreaking work~\cite{HLS19,FMX19,FMM22,FFMP22,CHX24}. 
Birkar states that there exists a uniform bound $N(n)$ satisfying the following.
For every $n$-dimensional klt Fano variety $X$, 
there exists an element $B\in |-NK_X|$ such that the pair $(X,B/N)$ has log canonical singularities. 
Roughly speaking, one can think of the boundedness of complements as effectively controlling, among all $n$-dimensional klt Fano varieties, the coefficients of some Calabi--Yau pair structure.
Our main theorem states that one can replace the dimension with the absolute complexity in the statement of Birkar's boundedness of complements.

\begin{theorem}\label{thm:bounded-complement}
Let $c>0$ be a real number.
There exists a positive integer $N\coloneqq N(c)$, depending only on $c$, satisfying the following.
Let $X$ be a klt Fano variety of absolute complexity at most $c$.
Then $X$ admits an $N$-complement.
\end{theorem}

The proof of Theorem~\ref{thm:bounded-complement} is, in principle, similar to that of~\cite{BMSZ18}. The main idea is to compare the singularities of the spectrum of the Cox ring to some anticanonical boundaries on $X$. We will introduce the notions of minimizing boundaries and optimal boundaries (see Definition~\ref{def:minimizing-boundary} and Definition~\ref{def:optimal-boundary}). 
These will be specially chosen boundaries among those that compute the absolute complexity of $X$. We will see that optimal boundaries lead to Calabi--Yau pairs of bounded index (see Theorem~\ref{thm:abs-complexity-complements}). 
In Theorem~\ref{thm:bounded-complements}, we will provide an improvement of Theorem~\ref{thm:bounded-complement} that generalizes the case $B=0$ of~\cite[Theorem 1.7]{Bir19}. As a consequence, we see that the set of all absolute complexities of klt Fano varieties forms a locally finite spectrum.

\begin{corollary}\label{cor:complemente-values}
The set
\[
\mathcal{C}_{\mathrm{Fano}}
\coloneqq
\left\{\widehat{c}(X)\mid X\text{ is a klt Fano variety }\right\}
\]
is a subset of $\qq_{\geq 0}$ that is locally finite in the analytic topology of $\rr$.
\end{corollary}

We will see that the same statement holds if we consider Fano type varieties of arbitrary dimension (see Theorem~\ref{thm:abs-complexity-complements}). We recall some known statements about the spectrum of absolute complexities. We know that $\mathcal{C}_{\mathrm{Fano}} \cap \left[0,1\right)=\{0\}$ and that if a Fano type variety $X$ satisfies $\widehat{c}(X)<1$, then $X$ is toric (see~\cite[Theorem 1.2]{BMSZ18}).
If $\widehat{c}(X)=1$, then a quasi-\'etale cover of degree at most two of $X$ is a cluster type variety (see~\cite[Theorem 7]{ELY25}). 
Moreover, we know that $\mathcal{C}_{\mathrm{Fano}}\cap [0,\frac{3}{2}] =\{0,1,\frac{3}{2}\}$ due to~\cite[Theorem 3 and Theorem 4]{ELY25}, and if $\widehat{c}(X)<2$, then $X$ is a hypersurface in a toric variety.
It is natural to wonder how the number of values of $\mathcal{C}_{\mathrm{Fano}}$ grows within each interval.
In Example~\ref{ex:sylvester-hypersurface}, we will see that the number $\#(\mathcal{C}_{\mathrm{Fano}}\cap [n,n+1])$
grows at least doubly exponentially with $n$. 
Example~\ref{ex:sylvester-hypersurface} is based on the work of Esser, Totaro, and Wang (see~\cite[Proposition 3.6 and Lemma 3.10]{ETW23} and~\cite[Section 5]{ETW26}). 
On the other hand, it is natural to wonder which rational numbers are attained as absolute complexities (see Question~\ref{quest1}).

The construction in Example~\ref{ex:translation} shows that for any rational number $q=\frac{a}{b}$ with $a,b\in \zz_{\geq 1}$ coprime, 
the value $q+n$ is the absolute complexity of a klt Fano variety for every $n>b$. Thus, we have an equality of sets 
$\mathcal{C}_{\mathrm{Fano}}/\zz = \qq/\zz$. This statement is similar to a recent result due to Watanabe, which states that 
every rational number above $2$ is the nef complexity of a klt Fano variety (see~\cite[Theorem 1.4]{Wat26}).
The nef complexity is a related invariant that measures how to decompose $-K_X$ as a sum of nef divisors. The nef complexity detects how far a variety is from a product of projective spaces (see~\cite[Theorem 1.4]{EFGMSWW25}).

Finally, we provide two more theorems that show how the absolute complexity gives dimension free boundedness results for Fano varieties. The first one states that klt Fano varieties of bounded absolute complexity admit a birational model with a fibration to a large projective space. 

\begin{theorem}\label{thm:toric-reduction}
Let $c>0$ be a real number.
There exists a positive integer $R\coloneqq R(c)$, depending only on $c$, satisfying the following.
Let $X$ be a klt Fano variety of absolute complexity less than $c$.
Then there exist a projective birational map $Y\dashrightarrow X$ and a fibration $Y\to\pp^\ell$ of relative dimension at most $R$.
\end{theorem}

The birational map $Y\dashrightarrow X$ and the fibration $Y\to \pp^\ell$ are called a {\em toric reduction} (see Definition~\ref{def:toric-reduction}).
The previous result is motivated by~\cite[Theorem 1.1]{Mor24a},
which studies finite actions on rationally connected varieties. 
The bounds in that theorem depend on the dimension. However, using the absolute complexity, one can prove Theorem~\ref{thm:toric-reduction}, which is independent of the dimension.
Finally, the Jordan property for the fundamental group of the smooth locus of Fano type varieties is deeply related to the absolute complexity.

\begin{theorem}\label{thm:Jordan-constant}
Let $c>0$ be a real number.
There exists a positive integer $J\coloneqq J(c)$, depending only on $c$, satisfying the following.
Let $X$ be a klt Fano variety of absolute complexity at most $c$.
Then the group $\pi_1^{\textup{\'et}}(X^{\mathrm{sm}})$ admits an
open normal abelian subgroup of rank at most $\dim X$ and index at most $J$.
\end{theorem}

The previous theorem is motivated by~\cite[Theorem 3]{BFMS22}.
Some other results controlling the rank of the abelian group
have been obtained by the author in~\cite[Theorem 5 and Theorem 6]{Mor21}. In Section~\ref{sec:main-theorems}, we will state some more technical versions of the theorems in the introduction.\\

\textbf{Acknowledgments:} The author would like to thank Joshua Enwright, Fernando Figueroa, Stefano Filipazzi, Yoshinori Gongyo, Christopher Hacon, Mirko Mauri, Roberto Svaldi, Jos\'e Ignacio Y\'a\~nez, and Juan Pablo Z\'u\~niga for several discussions related to the concept of complexity. In Appendix~\ref{appendix-A}, the author explains how AI was used in this project.

\section{Preliminaries} In this section, we present some preliminary definitions and results regarding absolute complexity, 
minimizing boundaries, and optimal boundaries.
We work over an algebraically closed field $\kk$ of characteristic zero.
For a field $\mathbb{F}=\qq$ or $\mathbb{F}=\rr$ and a divisor $D$ on a variety $X$, we write $|D|_{\mathbb{F}}$ for the set of effective $\mathbb{F}$-divisors on $X$ that are $\mathbb{F}$-linearly equivalent to $D$.
We write $\Sigma^n$ for a toric boundary of $n$-dimensional projective space
and $B^n$ for a toric boundary of the $n$-fold product of projective lines $(\pp^1)^n$.
For the basic notions related to singularities of the Minimal Model Program, we refer the reader to~\cite{KM98,Kol13}. For the basic notions on Cox rings, we refer the reader to~\cite{ADHL15}.

\subsection{Absolute complexity and minimizing boundaries}
In this subsection, we recall the concept of absolute complexity and introduce minimizing and optimal boundaries
for Fano varieties.

\begin{definition}
{\em 
Let $(X,B)$ be a log pair.
We say that it is {\em log Calabi--Yau} if 
$(X,B)$ has log canonical singularities
and $K_X+B\sim_\rr 0$. 
A pair $(X,\Gamma)$ is said to be of {\em log Calabi--Yau type}
if there exists $B\geq \Gamma$ for which $(X,B)$ is log Calabi--Yau.
}
\end{definition} 

\begin{definition}
{\em 
A normal projective variety $X$ is said to be of {\em Fano type} 
or a {\em Fano type variety} if there exists a boundary $B$ on $X$ such that the pair $(X,B)$ is klt and $-(K_X+B)$ is nef and big. 
}
\end{definition} 

The following remark gives an equivalent characterization of Fano type varieties. We may use both characterizations interchangeably. 

\begin{remark}\label{rem:two-FT-def}
{\em 
By~\cite[Definition 2.14]{Keb20}, a normal projective variety $X$ is of Fano type if and only if there exists a boundary divisor $B$ such that $(X,B)$ is klt, $B$ is big, and $K_X+B\sim_\qq 0$.
}
\end{remark} 

\begin{remark}\label{rem:FT-Cox}
{\em 
Let $X$ be a Fano type variety over an algebraically closed field $\kk$ of characteristic zero. 
Then the Cox ring $\Cox(X)$ of $X$ is finitely generated over $\kk$. 
This statement follows from~\cite[Corollary 5.3]{GOST15}.
}
\end{remark}

\begin{notation}
{\em 
Let $B$ be a boundary divisor on a variety $X$. We write $\#\Supp(B)$ for the number of prime components of $B$ and $\{B\}\coloneqq B-\lfloor B\rfloor$ for its fractional part.
}
\end{notation}

We now define the notions of absolute complexity and absolute fine complexity. While most of our theorems will deal with absolute complexity, the latter notion will be used to prove a result related to the boundedness of complements. 

\begin{definition}\label{def:abs-comp}
{\em
We define the \emph{complexity} of the pair $(X,B)$ to be
\[
c(X,B)\coloneqq\dim X+\dim_\qq\Cl_\qq(X)-|B|,
\]
where $\Cl_\qq(X)\coloneqq\Cl(X)\otimes_\zz\qq$ and $|B|$ is the sum of the coefficients of $B$.

Let $X$ be a normal projective variety.
We define the \emph{absolute complexity} of $X$ to be
\[
\widehat{c}(X)\coloneqq
\inf\left\{c(X,B)\mid B\in|-K_X|_{\rr}\text{ and }(X,B)\text{ is log canonical}\right\}.
\]
}
\end{definition} 

\begin{definition}\label{def:fine-complexity}
{\em 
Let $(X,B)$ be a log pair. 
Let $B=\sum_{\alpha=1}^r b_\alpha B_\alpha$ be the decomposition 
of $B$ into its prime components. 
We define the {\em fine complexity} of the pair to be 
\[
c_f(X,B)\coloneqq \dim X + \dim_\qq \langle B_1,\dots,B_r \rangle 
- |B|. 
\]
Here, $\langle B_1,\dots,B_r\rangle$ is the $\qq$-vector space generated by $B_1,\dots,B_r$ in $\Cl_\qq(X)$. 

Let $X$ be a normal projective variety. 
We define the {\em absolute fine complexity} of $X$ to be 
\[
\widehat{c}_f(X)\coloneqq\inf\{ c_f(X,B) \mid \text{$(X,B)$ is of log Calabi--Yau type }\}. 
\]
}
\end{definition} 

\begin{definition}\label{def:minimizing-boundary}
{\em 
Let $X$ be a normal projective variety. 
We say that $B\in|-K_X|_{\rr}$ with $(X,B)$ log canonical is a \emph{minimizing complexity boundary} if
\[
c(X,B)=\widehat{c}(X).
\]
When the context is clear, i.e., when we are discussing the minimization of the absolute complexity, we may simply call $B$ a \emph{minimizing boundary}.
}
\end{definition}

\begin{definition}\label{def:optimal-boundary}
{\em 
Let $X$ be a normal projective variety.
Let $B=\sum_{a=1}^r b_aB_a$ be a minimizing boundary on $X$, where $B_1,\dots,B_r$ are the prime components
and the $b_a$ are positive real numbers.
For $t=(t_1,\dots,t_r)\in[0,1]^r$, set $B_t\coloneqq\sum_{a=1}^r t_aB_a$.
We consider the polytope
\[
\mathcal{P}(X,B)\coloneqq
\left\{t\in[0,1]^r\mid B_t\in|-K_X|_{\rr}\text{ and }(X,B_t)\text{ is log canonical }\right\}
\subset [0,1]^r.
\]
We say that a minimizing boundary $B$ is an \emph{optimal minimizing complexity boundary} if its coefficient vector $(b_1,\dots,b_r)$ is a vertex of the polytope $\mathcal{P}(X,B)$.
Note that if $B_1\leq B_2$ are two effective divisors in $|-K_X|_\rr$, then $\mathcal{P}(X,B_1)$ is a face of $\mathcal{P}(X,B_2)$ and so a vertex of $\mathcal{P}(X,B_1)$ is also a vertex of $\mathcal{P}(X,B_2)$.
If the context is clear, we may just say that $B$ is an {\em optimal boundary} of $X$.
We may also say that $B$ is an {\em optimal complement} of $X$ or an {\em optimal complement} of $-K_X$.
}
\end{definition}

The following lemma states that every optimal boundary is rational.
It follows from the rationality of the vertices of log canonical polytopes (see, e.g.,~\cite[Lemma 3.7.2]{BCHM10} and~\cite[\S 4.7.1]{Fuj17}).

\begin{lemma}\label{lem:optimizing-rational}
Let $X$ be a Fano type variety.
Then every optimal boundary on $X$ is a rational boundary.
\end{lemma}

\begin{example}
{\em
Let $p,q,r\in\pp^1$ be three distinct points.
The pair $(\pp^1,\frac{2}{3}(p+q+r))$ is a log Calabi--Yau pair of complexity zero.
Therefore, $B\coloneqq\frac{2}{3}(p+q+r)$ is a minimizing boundary.
However, it is not an optimal boundary.
The optimal boundaries corresponding to the vertices of $\mathcal{P}(\pp^1,B)$ are
$p+q$, $p+r$, and $q+r$.
Indeed, $B$ belongs to the relative interior of the simplex generated by these three boundaries.
}
\end{example}

\begin{definition}\label{def:toric-reduction}
{\em 
Let $(X,B)$ be a log pair. We say that $(Y,B_Y)$ is a {\em crepant birational model} if there exists a birational map 
$\phi\colon Y \dashrightarrow X$ for which 
$p^*(K_X+B)=q^*(K_Y+B_Y)$ as $\rr$-Weil divisors, where
$p\colon Z\rightarrow X$ and $q\colon Z\rightarrow Y$ give a resolution of indeterminacy of $\phi$. 
In this case, we may say that $(Y,B_Y)$ is a {\em crepant birational model} of $(X,B)$.

Let $\pi\colon Y \rightarrow T$ be a projective fibration and let $(Y,B_Y)$ be a pair that is log Calabi--Yau over $T$. 
Let $(T,B_T)$ be a pair on $T$. We say that $\pi\colon (Y,B_Y)\rightarrow (T,B_T)$ is a {\em projective crepant fibration} if 
$(T,B_T)$ is the pair induced on $T$ by applying the canonical bundle formula for $(Y,B_Y)\rightarrow T$.

Let $(X,B)$ be a log pair.
A {\em toric reduction} of $(X,B)$
is a projective crepant fibration
$(Y,B_Y)\rightarrow (T,B_T)$ onto a toric log Calabi--Yau pair $(T,B_T)$ from a crepant birational model of $(X,B)$.
}
\end{definition}

\section{Main theorems} 
\label{sec:main-theorems}
In this short section, we explain some more refined versions of the theorems presented in the introduction. 
We show that minimizing and optimal boundaries play a fundamental role in the boundedness of complements, toric reductions, and 
the fundamental group of the smooth locus. Our first theorem asserts that the absolute complexity of a klt Fano variety 
controls many important features of the optimal complement. For instance, it controls the index, 
the number of fractional components, and the coregularity.

\begin{theorem}\label{thm:abs-complexity-complements}
Let $c>0$ be a real number.
There exist positive integers $N\coloneqq N(c)$ and $R\coloneqq R(c)$, depending only on $c$, satisfying the following.
Let $X$ be a klt Fano variety of absolute complexity at most $c$.
Let $B$ be an optimal boundary on $X$.
Then the following statements hold:
\begin{enumerate}
\item[(i)] we have $N(K_X+B)\sim 0$;
\item[(ii)] the coregularity of $(X,B)$ is at most $R$; 
\item[(iii)] the number of components of $B$ is bounded above by 
$\dim X + \dim_\qq\Cl_\qq(X)$; and
\item[(iv)] the number of components of $\{B\}$ is bounded above by $R$.
\end{enumerate} 
Furthermore, every minimizing boundary on $X$ is a convex combination of optimal boundaries.
\end{theorem}

The last part of the previous theorem is similar to the result of~\cite{EF24}. In~\cite[Theorem 2]{EF24}, Enwright and Figueroa show that a log Calabi--Yau pair of complexity zero is a convex combination of different toric pairs.
We will show that there is always an optimal complement which can be chosen to be equivariant with respect to a torus acting on $X$. Hence, for any torus $\TT$ acting on $X$, we can find an optimal $\TT$-invariant complement of $X$. 

\begin{theorem}\label{thm:T-equivariant-complement}
Let $X$ be a Fano type variety.
Let $\TT$ be a positive dimensional torus acting faithfully on $X$. 
Then we can find a $\TT$-equivariant optimal boundary $B$ on $X$.
\end{theorem} 

Theorem~\ref{thm:abs-complexity-complements} may not give a bounded complement if the dimension is controlled but the Picard rank is not. 
However, Birkar's boundedness of complements~\cite{Bir19} states that bounded complements exist for $n$-dimensional Fano varieties regardless of their Picard rank.
Thus, we use the notion of absolute fine complexity to obtain a result that generalizes both~\cite[Theorem 1.7]{Bir19}, with $B=0$, and Theorem~\ref{thm:abs-complexity-complements}(i).

\begin{theorem}\label{thm:bounded-complements}
Let $c>0$ be a real number. 
There exists a constant $N\coloneqq N(c)$, depending only on $c$, satisfying the following. 
Let $X$ be a Fano type variety with $\widehat{c}_f(X)\leq c$. 
Then $X$ admits an $N$-complement.
\end{theorem} 

The next theorem is the main geometric statement of this paper. 
We prove that whenever we control the absolute complexity of a klt Fano variety, 
we can construct a toric reduction of the optimal Calabi--Yau pair with bounded relative dimension.
As a consequence, we will deduce that the absolute complexity controls the degree of irrationality
of a klt Fano variety and of all its finite quasi-\'etale covers. 

\begin{theorem}\label{thm:toric-reduction-boundary}
Let $c>0$ be a real number.
There exist positive integers $R\coloneqq R(c)$ and $I\coloneqq I(c)$, depending only on $c$, satisfying the following.
Let $X$ be a klt Fano variety of absolute complexity at most $c$.
Let $B$ be an optimal boundary on $X$.
Then there exist a crepant birational map $(Y,B_Y)\dashrightarrow (X,B)$ and a crepant fibration
$(Y,B_Y)\to(\pp^\ell,\Sigma^\ell)$ of relative dimension at most $R$.
Moreover, $X$ and each of its finite quasi-\'etale covers have degree of irrationality at most $I$.
\end{theorem}

If $X$ is a klt Fano variety with absolute complexity bounded above by $c$, 
then we will show that the fundamental group $\pi_1^{\textup{\'et}}(X^{\mathrm{sm}})$ admits an open normal abelian subgroup 
of index at most $J(c)$ and rank at most $\dim X$. We prove that the same statement is valid if we delete
the round-down of any minimizing boundary from $X^{\mathrm{sm}}$.

\begin{theorem}\label{thm:fundamental-groups}
Let $c>0$ be a real number.
There exists a positive integer $J\coloneqq J(c)$, depending only on $c$, satisfying the following.
Let $X$ be a klt Fano variety of absolute complexity at most $c$.
Let $B$ be a minimizing boundary on $X$.
Then the profinite group $\pi_1^{\textup{\'et}}(X^{\mathrm{sm}}\setminus\Supp\lfloor B\rfloor)$ admits an open normal abelian subgroup of rank at most $\dim X$ and index at most $J$.
\end{theorem}

In the previous statement, the rank of a profinite group is the least number of topological generators.

\section{Absolute complexity and singularities of Cox rings}

In this section, we prove that the absolute complexity of a Fano variety is related to the log canonical threshold of the maximal homogeneous ideal of its Cox ring.
We begin by introducing some notation for homogeneous divisors on the Cox space.

\begin{notation}\label{not:Cox-Fano-type}
{\em
Let $X$ be a Fano type variety.
Let $Y\coloneqq\Spec(\Cox(X))$.
We let $q_X\colon Y\dashrightarrow X$ be the canonical quotient.
For an effective Weil divisor $W$ on $X$, we write $s_W\in\Cox(X)$ for the associated regular function.
For a prime divisor $P$ on $X$, we write $\overline{P}\subset Y$ for the vanishing locus of $s_P$ with its reduced scheme structure.
For an effective real divisor $B=\sum_{i=1}^k b_iB_i$ on $X$, where the $B_i$ are its prime components, we write $\overline{B}\coloneqq\sum_{i=1}^k b_i\overline{B_i}$ for the corresponding divisor on $Y$.
}
\end{notation}

\begin{lemma}\label{lem:CY-vs-lc}
Let $X$ be a Fano type variety.
Let $Y\coloneqq\Spec(\Cox(X))$ and let $q_X\colon Y\dashrightarrow X$ be the canonical quotient.
If $(X,B)$ is log Calabi--Yau, then $(Y,\overline{B})$ is log canonical.
Conversely, if $B\geq 0$ is a rational divisor and $(Y,\overline{B})$ is log canonical, then there exists $B^+\geq B$ such that $(X,B^+)$ is log Calabi--Yau.
\end{lemma}

\begin{proof}
The forward implication is proved in~\cite[Lemma 2.56]{ELY25}.

Conversely, assume that $(Y,\overline{B})$ is log canonical.
The proof of the converse is similar to that of~\cite[Theorem 3.2]{KO15}. We give a full argument for completeness.
The proof of~\cite[Theorem 4.9]{LS13} implies that $-(K_X+B)$ is pseudo-effective.
As $X$ is of Fano type, we conclude that $-(K_X+B)$ is effective.
We run a $-(K_X+B)$-MMP that terminates with $X\dashrightarrow X'$.
Let $B'$ be the push-forward of $B$ to $X'$.
We argue that $(X',B')$ is log canonical.
Note that this is not obvious, as we ran an anticanonical MMP.
However, since $q_X\colon Y\dashrightarrow X$ is a torus quotient, we can apply~\cite[Theorem~8.13(i)]{TY25} to conclude that $(X',B')$ is log canonical.
Since $-(K_{X'}+B')$ is semiample, we can find $H'\geq 0$ on $X'$ such that $(X',B'+H')$ is log Calabi--Yau.
By the negativity lemma, the log pull-back of $(X',B'+H')$ is a log Calabi--Yau pair $(X,B+H)$.
Thus, it suffices to set $B^+\coloneqq B+H$.
\end{proof}

The following lemma is an application of the multiplier ideal summation formula.

\begin{lemma}\label{lem:ideal-sums}
Let $(X;x)$ be a klt $\qq$-Gorenstein germ. Let $\mathfrak{a}_1,\dots,\mathfrak{a}_k$ be finitely many ideal sheaves on $X$.
For each $j\in\{1,\dots,k\}$, we denote by $f_{j,1},\dots,f_{j,r_j}$ a set of generators of $\mathfrak{a}_j$. Let $t_1,\dots,t_k$ be nonnegative real numbers.
Then the pair
\begin{equation}\label{eq:ideal-pair}
\left(X,\prod_{j=1}^k\mathfrak{a}_j^{t_j}\right)
\end{equation}
is log canonical if and only if we can find nonnegative real numbers $t_{j,i}$ with $\sum_{i=1}^{r_j}t_{j,i}=t_j$ for each $j$ such that the pair
\begin{equation}\label{eq:sum-pairs}
\left(X,\sum_{j=1}^k\sum_{i=1}^{r_j}t_{j,i}\dv(f_{j,i})\right)
\end{equation}
is log canonical.
\end{lemma}

\begin{proof}
First, assume that the pair~\eqref{eq:ideal-pair} is log canonical.
Therefore, for every sufficiently small $\epsilon>0$, the pair
\begin{equation}\label{eq:e-ideal-pair}
\left(X,\prod_{j=1}^k\mathfrak{a}_j^{(1-\epsilon)t_j}\right)
\end{equation}
is klt. As the pair~\eqref{eq:e-ideal-pair} is klt, we have
\[
\oo_X=
\mathcal{J}\left(X,\prod_{j=1}^k\mathfrak{a}_j^{(1-\epsilon)t_j}\right)
=
\sum_{\substack{t_{j,i}\geq 0\\
\sum_i t_{j,i}=(1-\epsilon)t_j}}
\mathcal{J}\left(X,\sum_{j,i}t_{j,i}\dv(f_{j,i})\right).
\]
We conclude that one of the summands on the right-hand side must be the trivial ideal, so the corresponding pair must be klt.
By closedness of the log canonical condition, we conclude that a pair of the form~\eqref{eq:sum-pairs} must be log canonical.

For the converse, assume that the pair~\eqref{eq:sum-pairs} is log canonical.
Then, for every divisorial valuation $E$ over $X$, we have
\[
a_X(E)\geq\sum_{j,i}t_{j,i}\ord_E(f_{j,i})
\geq\sum_j\left(\sum_i t_{j,i}\right)\min_i\ord_E(f_{j,i})
=\sum_j t_j\ord_E(\mathfrak{a}_j).
\]
Hence, we conclude that the pair~\eqref{eq:ideal-pair} is log canonical.
\end{proof}

The following is the crucial lemma of this paper. It expresses the absolute complexity of a Fano variety in terms of a log canonical threshold on its Cox space.

\begin{lemma}\label{lem:abs-complexity-sing-Cox}
Let $X$ be a Fano type variety.
Let $\mathfrak{m}$ be the maximal homogeneous ideal of the Cox ring of $X$.
Let $Y\coloneqq\Spec(\Cox(X))$ and set $\tau\coloneqq\lct(Y;\mathfrak{m})$.
Then we have $\dim Y=\tau+\widehat{c}(X)$.
Moreover, if $B\geq 0$ is an effective real divisor with $|B|=\tau$ and $(Y,\overline{B})$ is log canonical, then $B$ is a minimizing boundary.
\end{lemma}

\begin{proof}
Set $d\coloneqq\dim Y$. We argue that $\tau=d-\widehat{c}(X)$.
First, if $B\sim_\qq -K_X$ is any minimizing boundary, we know that $|B|=d-\widehat{c}(X)$.
By Lemma~\ref{lem:CY-vs-lc}, we know that $(Y,\overline{B})$ is log canonical and $|\overline{B}|=d-\widehat{c}(X)$.
The section $s_P$ associated to each prime component $P$ of $B$ belongs to $\mathfrak{m}$.
Therefore, we have $\tau\geq d-\widehat{c}(X)$.

On the other hand, let $f_1,\dots,f_k$ be homogeneous generators of $\mathfrak{m}$ with respect to the $\Cl(X)$-grading.
By definition, $(Y,\mathfrak{m}^\tau)$ is log canonical.
By Lemma~\ref{lem:ideal-sums}, we can find nonnegative real numbers $a_1,\dots,a_k$ such that
\[
\left(Y,\sum_{i=1}^k a_i\dv(f_i)\right)
\quad\text{is log canonical and}\quad
\sum_{i=1}^k a_i=\tau.
\]
Since each $f_i$ is homogeneous with respect to the $\Cl(X)$-grading, we have $\dv(f_i)=\overline{B_i}$ for some boundary divisor $B_i$ on $X$.
Hence, the pair $(Y,\sum_{i=1}^k a_i\overline{B_i})$ is log canonical.
Thus, by Lemma~\ref{lem:CY-vs-lc}, we conclude that the pair $(X,\sum_{i=1}^k a_iB_i)$ is log Calabi--Yau.
We conclude that $d-\tau\geq\widehat{c}(X)$, so $d-\widehat{c}(X)\geq\tau$.
It follows that $\dim Y=\tau+\widehat{c}(X)$.
The last statement follows from the preceding argument.
\end{proof}

The following lemma follows from Bertini's theorem and inversion of adjunction (see, e.g.,~\cite[Theorems~4.8 and~7.5]{Kol97}).

\begin{lemma}\label{lem:slicing}
Let $(Y;y)$ be a Gorenstein klt germ and let $\mathfrak{a}_1,\dots,\mathfrak{a}_k$ be primary ideals supported at the closed point $y$.
Assume that $(Y,\mathfrak{a}_1^{1+\epsilon})$ is log canonical for sufficiently small $\epsilon>0$.
Let $H$ be a general member of a generating system of $\mathfrak{a}_1$. Then $H$ is Gorenstein and klt.
For every $u=(u_1,\dots,u_k)\in\rr_{\geq 0}^k$ with $u_1\geq 1$, the pair
\[
\left(Y,\prod_{i=1}^k\mathfrak{a}_i^{u_i}\right)
\]
is log canonical if and only if the pair
\[
\left(H,(\mathfrak{a}_1\oo_H)^{u_1-1}\prod_{i=2}^k(\mathfrak{a}_i\oo_H)^{u_i}\right)
\]
is log canonical.
\end{lemma}

Now, we turn to proving that absolute complexities bounded above take only finitely many values.

\begin{theorem}\label{thm:finiteness-of-abs-comp}
Let $c>0$ be a real number. 
The set
\[
\mathcal{C}_{\mathrm{FT}}\cap[0,c] =
\{ \widehat{c}(X) \mid \text{ $X$ is a Fano type variety }\} \cap [0,c]
\]
is a finite set of rational numbers.
\end{theorem}

\begin{proof}
As usual, we denote by $Y$ the Cox space of $X$ and by $\mathfrak{m}$ its maximal homogeneous ideal.
Assume that $\widehat{c}(X)\leq c$.
Therefore, we have $\dim Y-\tau\leq c$, where $\tau=\lct(Y;\mathfrak{m})$.
Applying Lemma~\ref{lem:slicing} successively $\lceil\tau\rceil-1$ times, we obtain a Gorenstein klt germ $H$ such that
\[
\tau=\lct(Y;\mathfrak{m})=\lct(H;\mathfrak{m}\oo_H)+\lceil\tau\rceil-1,
\]
where $\dim H\leq c+1$. Therefore, by the ACC for log canonical thresholds, we conclude that the values $\widehat{c}(X)$ satisfy the DCC (see, e.g.,~\cite{HMX14}).
Furthermore, these log canonical thresholds are rational and have rational accumulation points by~\cite[Theorem~1.11]{HMX14}.

Now, it suffices to show that the values $\widehat{c}(X)$ satisfy the ACC.
Assume that we have a sequence $X_i$ of klt Fano varieties with $\widehat{c}(X_i)\nearrow\gamma_\infty\leq c$.
Let $Y_i$ be the corresponding Cox spaces and $\mathfrak{m}_i$ the corresponding maximal homogeneous ideals.
Set $\tau_i\coloneqq\lct(Y_i;\mathfrak{m}_i)$.
For each $i$, let $H_{i,1},\dots,H_{i,\lfloor\tau_i\rfloor+1}$ be the divisors of general elements of $\mathfrak{m}_i$.
Therefore, the pair
\[
\left(Y_i,\sum_{j=1}^{\lfloor\tau_i\rfloor}H_{i,j}
+(\tau_i-\lfloor\tau_i\rfloor)H_{i,\lfloor\tau_i\rfloor+1}\right)
\]
is log canonical.
Passing to a subsequence, we may assume that $d\coloneqq\lceil\widehat{c}(X_i)\rceil$ is constant and that $\tau_i\notin\zz$ for every $i$.
Thus, the values $\tau_i-\lfloor\tau_i\rfloor=d-\widehat{c}(X_i)$ decrease strictly to some $\tau_\infty\in\qq$ by~\cite[Theorem~1.11]{HMX14}.
Set $H_i\coloneqq H_{i,1}\cap\dots\cap H_{i,\lfloor\tau_i\rfloor}$ and $D_i\coloneqq H_{i,\lfloor\tau_i\rfloor+1}|_{H_i}$.
Since $\tau_\infty<\tau_i-\lfloor\tau_i\rfloor$, adjunction gives a klt pair $(H_i,\tau_\infty D_i)$ of dimension $d$.
By~\cite[Definition~2.12 and Lemma~2.13]{Zhu24}, we can choose an $m$-complement $(H_i,\tau_\infty D_i+G_i)$, with $m$ independent of $i$, such that the vertex is an lc center of the complement.
We may assume that $m\tau_\infty$ is integral and that $q\coloneqq\tau_\infty+1/m\leq 1$.
Since $H_i$ is Gorenstein, $mG_i$ is an effective Cartier divisor passing through the vertex.
Thus, $\lct(H_i;\mathfrak{m}_i\oo_{H_i})\geq q$, so by Bertini's theorem and inversion of adjunction the pair
\[
\left(Y_i,\sum_{j=1}^{\lfloor\tau_i\rfloor}H_{i,j}
+qH_{i,\lfloor\tau_i\rfloor+1}\right)
\]
is log canonical for every $i$.
For $i$ sufficiently large, we have $q>\tau_i-\lfloor\tau_i\rfloor$, contradicting the definition of $\tau_i$ by Lemma~\ref{lem:ideal-sums}.
We deduce that the values $\widehat{c}(X)$ satisfy the ACC.
By~\cite[Theorem 5]{ELY25}, we know that $\widehat{c}(X)$ is rational for any klt Fano variety.
By the previous argument, the values $\widehat{c}(X)$ in $[0,c]$ satisfy the ACC and the DCC, so they form a finite set.
This finishes the proof.
\end{proof}

\section{Coefficients of the optimal boundary}

In this section, we study the coefficients of optimal boundaries for klt Fano varieties.
We also give an upper bound for the number of fractional components of an optimal boundary.
Throughout this section, we use the following notation.

\begin{notation}\label{not:dlt-optimal}
{\em
Let $X$ be a $\qq$-factorial klt Fano type variety.
Let $B$ be an optimal boundary on $X$.
Assume that the log Calabi--Yau pair $(X,B)$ is dlt.
Write $S_1,\dots,S_k$ for the prime components of $\lfloor B\rfloor$
and $B_1,\dots,B_j$ for the prime components of $\{B\}$, so that
\[
B=\sum_{a=1}^k S_a+\sum_{a=1}^j \lambda_a B_a.
\]
We write $\lambda\coloneqq|\{B\}|=\sum_{a=1}^j\lambda_a$.
As above, we write $Y\coloneqq\Spec(\Cox(X))$ and let $\mathfrak{m}$ be the maximal homogeneous ideal of $\Cox(X)$.
We define
\[
\mathcal{S}\coloneqq\langle s_{S_a}\mid 1\leq a\leq k\rangle+\mathfrak{m}^2
\]
and, when $j\geq 1$,
\[
\mathcal{B}_1\coloneqq\langle s_{B_1}\rangle+\mathfrak{m}^2
\qquad\text{and}\qquad
\mathcal{B}_2\coloneqq\langle s_{B_a}\mid 2\leq a\leq j\rangle+\mathfrak{m}^2.
\]
Below, we refer to $\mathcal{S}$ as the ideal sheaf on $Y$ associated to the integral components of $B$.
Analogously, we refer to $\mathcal{B}_1$ and $\mathcal{B}_2$ as the ideal sheaves on $Y$ associated to the first fractional component of $B$ and to all the other fractional components of $B$, respectively.
}
\end{notation}

First, we argue that the classes of $B_1,\dots,B_j$ must be $\qq$-linearly independent.

\begin{lemma}\label{lem:Q-linear}
We use Notation~\ref{not:dlt-optimal}.
The classes $[B_1],\dots,[B_j]$ are $\qq$-linearly independent in $\Cl_\qq(X)$.
\end{lemma}

\begin{proof}
Assume that $[B_1],\dots,[B_j]$ are not $\qq$-linearly independent.
Then we can find $r_1,\dots,r_j\in\qq$, not all zero, such that
\[
\Gamma\coloneqq r_1B_1+\dots+r_jB_j\sim_\qq 0.
\]
Since $(X,B)$ is dlt and $B_1,\dots,B_j$ are all components of $\{B\}$, the pairs $(X,B\pm\epsilon\Gamma)$ are log Calabi--Yau for $\epsilon>0$ sufficiently small.
We compute the complexities of these new pairs and obtain
\[
c(X,B\pm\epsilon\Gamma)
=c(X,B)\mp\epsilon\sum_{a=1}^jr_a
=\widehat{c}(X)\mp\epsilon\sum_{a=1}^jr_a.
\]
If $\sum_{a=1}^jr_a\neq 0$, then we obtain a log Calabi--Yau pair on $X$ whose complexity is less than $\widehat{c}(X)$, a contradiction.
Thus, $\sum_{a=1}^jr_a=0$.
In particular, both boundaries $B\pm\epsilon\Gamma$ are minimizing boundaries.
This contradicts the fact that $B$ is an optimal boundary, since it lies in the relative interior of a nontrivial segment in $\mathcal{P}(X,B)$.
\end{proof}

Now, we analyze the exponents of log canonical pairs involving the ideals $\mathcal{S}$, $\mathcal{B}_1$, and $\mathcal{B}_2$.

\begin{lemma}\label{lem:unique-exponent}
We use Notation~\ref{not:dlt-optimal} with $j\geq 1$.
Let $X$ be a $\qq$-factorial klt Fano type variety and let $Y$ be its Cox space.
Let $B$ be an optimal boundary on $X$.
Let $\lambda$ be the sum of the coefficients of $\{B\}$.
Let $\mathcal{S}$, $\mathcal{B}_1$, and $\mathcal{B}_2$ be the ideal sheaves associated to the integral components of $B$, the first fractional component of $B$, and the remaining fractional components of $B$, respectively.
Then, for $0\leq t\leq\lambda$, the pair
\[
\left(Y,\mathcal{S}^k\mathcal{B}_1^t\mathcal{B}_2^{\lambda-t}\right)
\]
is log canonical if and only if $t=\lambda_1$.
\end{lemma}

\begin{proof}
Assume that the pair is log canonical for some $t\neq\lambda_1$ in the range $[0,\lambda]$.
Note that the sum of the exponents of the ideals equals $k+\lambda$.
By Lemma~\ref{lem:ideal-sums}, the pair
\begin{equation}\label{eq:lc-pair}
\left(Y,\sum_{a=1}^{n_1}t_{1,a}\dv(f_a)
+\sum_{a=1}^{n_2}t_{2,a}\dv(g_a)
+\sum_{a=1}^{n_3}t_{3,a}\dv(h_a)\right)
\end{equation}
is log canonical for some nonnegative coefficients satisfying
\[
\sum_{a=1}^{n_1}t_{1,a}=k,
\qquad
\sum_{a=1}^{n_2}t_{2,a}=t,
\qquad\text{and}\qquad
\sum_{a=1}^{n_3}t_{3,a}=\lambda-t.
\]
Here the $f_a$, $g_a$, and $h_a$ are generators of $\mathcal{S}$, $\mathcal{B}_1$, and $\mathcal{B}_2$, respectively, chosen as in Notation~\ref{not:dlt-optimal}.

We argue that all the $f_a$ appearing with positive coefficient must be among $s_{S_1},\dots,s_{S_k}$.
Analogously, the $g_a$ appearing with positive coefficient must equal $s_{B_1}$, and the $h_a$ appearing with positive coefficient must be among $s_{B_2},\dots,s_{B_j}$.
Indeed, let $v$ be a divisorial valuation computing $\lct(Y;\mathfrak{m})$.
The valuation $v$ takes a value of at least $2v(\mathfrak{m})$ on every generator of $\mathcal{S}$, $\mathcal{B}_1$, or $\mathcal{B}_2$ that comes from $\mathfrak{m}^2$.
Thus, by evaluating $v$ on the boundary in~\eqref{eq:lc-pair}, we see that all the generators appearing with positive coefficient must be of the form $s_P$, where $P$ is a prime component of $B$.

Now, applying Lemma~\ref{lem:CY-vs-lc} to the log canonical pair~\eqref{eq:lc-pair} and collecting the coefficients of each prime divisor, we obtain a log Calabi--Yau pair of the form
\[
\left(X,\sum_{a=1}^k\alpha_aS_a+tB_1+\sum_{a=2}^j\beta_aB_a\right).
\]
The values $\alpha_a$ add up to $k$, and $\alpha_a\leq 1$ for each $a\in\{1,\dots,k\}$.
Thus, we deduce that $\sum_{a=1}^k\alpha_aS_a=S_1+\dots+S_k$.
Hence, the previous log Calabi--Yau pair equals
\[
\left(X,S_1+\dots+S_k+tB_1+\sum_{a=2}^j\beta_aB_a\right).
\]
If $t\neq\lambda_1$, then we obtain a nontrivial linear relation among the classes $[B_1],\dots,[B_j]$ in $\Cl_\rr(X)$.
This contradicts Lemma~\ref{lem:Q-linear}.
\end{proof}

Now, we prove that if $\widehat{c}(X)<c$, then any optimal boundary on $X$ has coefficients in a finite set $\Lambda_c$ that depends only on $c$.

\begin{proposition}\label{prop:finite-coeff}
Let $c>0$ be a real number.
There exists a finite set $\Lambda_c\subseteq\qq\cap[0,1]$, depending only on $c$, satisfying the following.
Let $X$ be a $\qq$-factorial Fano type variety with $\widehat{c}(X)\leq c$.
Then any optimal boundary on $X$ has coefficients in $\Lambda_c$.
\end{proposition}

\begin{proof}
Assume that the statement is false.
Let $X_i$ be a sequence of $\qq$-factorial varieties of Fano type with $\widehat{c}(X_i)\leq c$.
Let $B^{(i)}$ be an optimal boundary on $X_i$.
By Lemma~\ref{lem:optimizing-rational}, each $B^{(i)}$ is a rational boundary.
We replace each $(X_i,B^{(i)})$ by a $\qq$-factorial dlt modification.
By pushing forward divisors from the $\qq$-factorial dlt modification, we see that optimality is preserved.
We use Notation~\ref{not:dlt-optimal} for each $i$.

Fix an ordering of the integral and fractional components of $B^{(i)}$ for each $i$.
We may assume that $(X_i,B^{(i)})$ is a $\qq$-factorial dlt log Calabi--Yau pair.
Write
\[
B^{(i)}=\sum_{a=1}^{k_i}S_{i,a}+\sum_{a=1}^{j_i}\lambda_{i,a}B_{i,a}
\qquad\text{and}\qquad
\lambda_i\coloneqq\sum_{a=1}^{j_i}\lambda_{i,a}.
\]
Let $Y_i$ be the Cox space of $X_i$.
Write $\mathcal{S}_i$ for the ideal sheaf on $Y_i$ associated to the integral components of $B^{(i)}$.
Write $\mathcal{B}_{i,1}$ for the ideal sheaf on $Y_i$ associated to the first fractional component of $B^{(i)}$ and $\mathcal{B}_{i,2}$ for the ideal sheaf on $Y_i$ associated to all the other fractional components of $B^{(i)}$.
Assume, for the sake of contradiction, that the first fractional coefficients $\lambda_{i,1}$ form an infinite subset of $(0,1)$.
By Lemma~\ref{lem:unique-exponent}, the pair
\begin{equation}\label{eq:pair-in-Y_i}
\left(Y_i,\mathcal{S}_i^{k_i}\mathcal{B}_{i,1}^t
\mathcal{B}_{i,2}^{\lambda_i-t}\right)
\end{equation}
is log canonical if and only if $t=\lambda_{i,1}$, provided that $t\in[0,\lambda_i]$.
Set $m_i\coloneqq\lfloor\lambda_i-\lambda_{i,1}\rfloor$.
We can apply Lemma~\ref{lem:slicing} $k_i+m_i$ times to obtain a pair
\begin{equation}\label{eq:pair-in-H}
\left(H_i,\mathcal{J}_{i,1}^{t}\mathcal{J}_{i,2}^{\lambda_i-t-m_i}\right),
\end{equation}
where $\mathcal{J}_{i,a}\coloneqq\mathcal{B}_{i,a}\oo_{H_i}$ for $a=1,2$.
By construction, the dimension of $H_i$ is at most $c+3$.
Furthermore, the sum $t+(\lambda_i-t-m_i)=\lambda_i-m_i$ belongs to a finite set by Theorem~\ref{thm:finiteness-of-abs-comp}.
Passing to a subsequence, we may assume that $\dim H_i$ and $\lambda_i-m_i$ are constant.
By Lemma~\ref{lem:unique-exponent}, the pair~\eqref{eq:pair-in-H} is log canonical if and only if $t=\lambda_{i,1}$, provided that $t\in[0,\lambda_i-m_i]$.
Otherwise, by inversion of adjunction, we obtain a log canonical pair of the form~\eqref{eq:pair-in-Y_i} for which $t\in[0,\lambda_i]$ and $t\neq\lambda_{i,1}$, a contradiction.

Note that all the points
\[
(\lambda_{i,1},\lambda_i-\lambda_{i,1}-m_i)\in[0,1]^2
\]
belong to the same line segment $L\subseteq[0,1]^2$ and form an infinite set, since the first coordinates form an infinite set.
Thus, after passing to a subsequence, we may assume that they converge to a point $(\lambda_{\infty,1},\mu_\infty)$ on the same line segment $L$.
By construction,
\begin{equation}\label{eq:limit-lct}
\lct\left(H_i;\mathcal{J}_{i,1}^{\lambda_{\infty,1}}
\mathcal{J}_{i,2}^{\mu_\infty}\right)<1.
\end{equation}
However, since $(\lambda_{i,1},\lambda_i-\lambda_{i,1}-m_i)\to(\lambda_{\infty,1},\mu_\infty)$, the sequence of log canonical thresholds in~\eqref{eq:limit-lct} must converge to $1$ from below, a contradiction.
Thus, $\lambda_{i,1}$ must belong to a finite set that depends only on $c$.
The same argument applies to any other coefficient, as our ordering was arbitrary.
\end{proof}

To conclude this section, we control the number of fractional prime components of an optimal boundary in terms of the absolute complexity.
Note that controlling the number of integral components is impossible, as shown by the example of toric varieties.

\begin{proposition}\label{prop:bound-frac}
Let $c>0$ be a real number.
There exists a constant $f\coloneqq f(c)$, depending only on $c$, satisfying the following.
Let $X$ be a Fano type variety with $\widehat{c}(X)\leq c$.
Let $B$ be an optimal boundary on $X$.
Then $\{B\}$ has at most $f$ prime components.
\end{proposition}

\begin{proof}
We replace $(X,B)$ by a $\qq$-factorial dlt modification.
Note that this replacement does not change the number of fractional components.
Furthermore, optimality of the boundary is preserved under $\qq$-factorial dlt modifications.
We write
\[
B=\sum_{a=1}^kS_a+\sum_{a=1}^j\lambda_aB_a,
\qquad 0<\lambda_a<1.
\]
Let $Y\coloneqq\Spec(\Cox(X))$ be the Cox space of $X$.
Let $T_X$ be the characteristic quasitorus of $X$.
Write $x_1,\dots,x_k$ for the regular functions on $Y$ corresponding to the prime divisors $S_1,\dots,S_k$.
Write $y_1,\dots,y_j$ for the regular functions on $Y$ corresponding to the prime divisors $B_1,\dots,B_j$.
Set $x\coloneqq(x_1,\dots,x_k)$, $y\coloneqq(y_1,\dots,y_j)$, and $Z\coloneqq V(x_1,\dots,x_k)$.
By Krull's height theorem and~\cite[Lemma 2.4.3]{BMSZ18}, at a general point $p\in Z$, the functions $x_1,\dots,x_k$ form part of a regular system of parameters.
Furthermore, $y_a(p)\neq 0$ for each $a\in\{1,\dots,j\}$ at such a point $p$.

On the other hand, by Lemma~\ref{lem:Q-linear}, the classes $[B_1],\dots,[B_j]$ are $\qq$-linearly independent.
Therefore, the corresponding characters induce a surjective homomorphism $T_X\to\G_m^j$.
It follows that the morphism $y\colon Y\to\mathbb{A}^j$ maps the orbit $T_X\cdot p\subseteq Z$ onto $\G_m^j$.
In particular, $\rank\bigl(d_py|_{T_pZ}\bigr)=j$.
As $\rank(d_px)=k$ and $T_pZ=\ker(d_px)$, we conclude that
$\rank d_p(x,y)=k+j$.
Thus, the morphism $(x,y)\colon Y\to\mathbb{A}^{k+j}$ is dominant.
As a consequence, the regular functions $x_1,\dots,x_k,y_1,\dots,y_j$ are algebraically independent.
We conclude that
\begin{equation}\label{eq:bounding-supp}
k+j\leq\dim Y=\dim X+\dim_\qq\Cl_\qq(X).
\end{equation}
Subtracting $k+\sum_{a=1}^j\lambda_a$ from both sides, we get
\[
\sum_{a=1}^j(1-\lambda_a)\leq\widehat{c}(X)\leq c.
\]
By Proposition~\ref{prop:finite-coeff}, each $1-\lambda_a$ belongs to the finite set of positive rational numbers
$\{1-b\mid b\in\Lambda_c\cap(0,1)\}$, where $\Lambda_c$ depends only on $c$.
Let $\epsilon_c>0$ be smaller than every element of this set.
The value of $\epsilon_c$ depends only on $c$.
Thus, we conclude that
\[
\epsilon_c j\leq\sum_{a=1}^j(1-\lambda_a)\leq\widehat{c}(X)\leq c.
\]
This implies that $j$ is bounded above by $c\epsilon_c^{-1}$.
\end{proof}

\section{The fibration induced by the optimal complement}

In this section, we study the fibration on a dlt modification induced by an optimal complement.
We first construct a toric reduction of a dlt modification of the optimal log Calabi--Yau pair.
Afterwards, we use this fibration to prove the main theorems of this paper. 
Recall that $B^\ell$ denotes the toric boundary of $(\pp^1)^\ell$.
We start with the following lemma, a standard consequence of the canonical bundle formula. 

\begin{lemma}\label{lem:cbf-Stein}
Let $(X,B)$ be a log Calabi--Yau pair.
Let $f\colon X\rightarrow Z$ be a projective morphism.
Let $(Z,B_Z,\mathbf{M}_Z)$ be the generalized pair induced on $Z$ by the canonical bundle formula. 
Let $X\rightarrow W \rightarrow Z$ be the Stein factorization of $f$.
Write $h\colon W \rightarrow Z$.
Then the divisorial branch locus of $h$ is contained in the support of $B_Z$.
If $Z$ is smooth, then the branch locus of $h$ is contained in the support of $B_Z$.
\end{lemma}

\begin{proof}
Let $(W,B_W,\mathbf{N}_W)$ be the generalized pair obtained by the canonical bundle formula (see, e.g.,~\cite{Fil18}).
Let $R_h$ be the ramification divisor of $W\rightarrow Z$.
By the canonical bundle formula for finite morphisms, we have 
\[
B_Z = \frac{1}{\deg(h)}(B_W+R_h)
\]
(see, e.g.,~\cite[\text{Theorem~4.5, Equation~(4.4)}]{HL21}). 
Since $B_W\geq 0$, we get $B_Z\geq \frac{1}{\deg(h)}h_*R_h$.
Therefore, we conclude that every branch divisor of $h$ is contained in the support of $B_Z$. If $Z$ is smooth, the last statement follows from purity of the branch locus.
\end{proof} 

\begin{proposition}\label{prop:dlt-mod-optimal-pair}
Let $c>0$ be a real number.
There exists a constant $R\coloneqq R(c)$, depending only on $c$, satisfying the following.
Let $X$ be a Fano type variety with $\widehat{c}(X)<c$.
Let $B$ be an optimal boundary on $X$.
Then there exists a $\qq$-factorial dlt modification $f\colon(Y,B_Y)\to(X,B)$
with a projective crepant fibration
$\pi\colon(Y,B_Y)\to((\pp^1)^\ell,B^\ell)$ of relative dimension at most $R$.
\end{proposition}

\begin{proof}
We may assume that $(X,B)$ is a $\qq$-factorial dlt pair.
Set $S\coloneqq\lfloor B\rfloor$ and write $S=S_1+\dots+S_k$, where $S_1,\dots,S_k$ are its prime components.
Let $\kk$ be the ground field and let
\[
N_S\coloneqq\{u\in\kk(X)^*\mid\Supp(\dv(u))\subseteq\Supp(S)\}
\]
be the multiplicative group of rational functions whose zeros and poles are supported on $S$.
Set $M_S\coloneqq N_S/\kk^*$ and $\ell\coloneqq\rank M_S$.
By Proposition~\ref{prop:bound-frac}, we know that $\dim X-\ell\leq R(c)$ for some constant $R(c)$ depending only on $c$.
Choose $u_1,\dots,u_\ell\in N_S$ whose classes form a $\zz$-basis of the lattice $M_S$.
The proof of Proposition~\ref{prop:bound-frac} implies that $u_1,\dots,u_\ell$ are algebraically independent.
Indeed, their pull-backs to the Cox space are, up to nonzero constants, Laurent monomials in the $x_a=s_{S_a}$ with $\qq$-linearly independent exponent vectors.
We obtain a rational map
\[
\begin{aligned}
\pi_0\colon X&\dashrightarrow(\pp^1)^\ell,\\
x&\longmapsto\bigl([1:u_1(x)],\dots,[1:u_\ell(x)]\bigr).
\end{aligned}
\]
The zero and pole divisors of $u_1$ are supported on $S$.
Thus, the intersection of their supports is a union of log canonical centers of $(X,B)$.
After finitely many blow-ups of strata of $(X,B)$, we may assume that these supports are disjoint.
Proceeding similarly with $u_2,\dots,u_\ell$, we obtain a further $\qq$-factorial dlt modification $f\colon(Y,B_Y)\to(X,B)$ on which $\pi_0$ induces a morphism $\pi\colon Y\to(\pp^1)^\ell$.
By construction, we have
\[
\pi^{-1}(\Supp(B^\ell))\subseteq\Supp\lfloor B_Y\rfloor.
\]
Thus, we conclude that $\pi\colon(Y,B_Y)\to((\pp^1)^\ell,B^\ell)$ is a projective crepant morphism.

Let
\[
Y\xrightarrow{g}T\xrightarrow{\nu}(\pp^1)^\ell
\]
be the Stein factorization of $\pi$.
By Lemma~\ref{lem:cbf-Stein}, the finite morphism $\nu$ must be \'etale over the algebraic torus $\G_m^\ell$.
Indeed, the branch divisors of $\nu$ 
must be contained in the boundary divisor 
$B^\ell$ (see, e.g.,~\cite[\S 2.2]{FS25}).
Therefore, the pair obtained on $T$ by the canonical bundle formula is a toric log Calabi--Yau pair $(T,B_T)$ (see, e.g.,~\cite[Proposition~3.32 and Remark~3.33]{Mor21}).

Finally, we observe that $\nu$ is an isomorphism.
Write $T^\circ\coloneqq\nu^{-1}(\G_m^\ell)$.
The pull-backs of characters are given by
\[
M(\G_m^\ell)\xrightarrow{\nu^*}M(T^\circ)\xrightarrow{g^*}M_S, 
\]
where $M(\G_m^\ell)$ denotes the character lattice of the torus $\G_m^\ell$.
Indeed, pulling back a character of $\G_m^\ell$ to $Y$ via $\pi=\nu\circ g$ gives a Laurent monomial in $u_1,\dots,u_\ell$, viewed as rational functions on $Y$.
The pull-backs of the coordinate characters are the classes of $u_1,\dots,u_\ell$, which generate $M_S$ as a group.
Since the pull-back $g^*$ is injective, we see that the pull-back $\nu^*$ is surjective.
This can only happen if the morphism $\nu$ is unramified in codimension one.
Since $(\pp^1)^\ell$ is a smooth toric variety, we conclude that $\nu$ is \'etale and hence an isomorphism, as $T$ is connected.
\end{proof}

We now turn to the proof of Theorem~\ref{thm:abs-complexity-complements}.

\begin{proof}[Proof of Theorem~\ref{thm:abs-complexity-complements}]
Let $c>0$ be a real number.
Let $X$ be a klt Fano variety of absolute complexity at most $c$.
Let $B$ be an optimal boundary on $X$.
We may assume that $(X,B)$ is a dlt log Calabi--Yau pair and that $X$ is $\qq$-factorial.
By Proposition~\ref{prop:bound-frac}, we know that $\#\Supp(\{B\})$ is bounded above in terms of $c$.
This proves (iv).
The proof of Proposition~\ref{prop:bound-frac} implies that
\[
\#\Supp(B)\leq\dim X+\dim_\qq\Cl_\qq(X).
\]
This proves (iii).
Indeed, this is explicit in~\eqref{eq:bounding-supp}.
Now we can apply Proposition~\ref{prop:dlt-mod-optimal-pair} to obtain a $\qq$-factorial dlt modification $f\colon(Y,B_Y)\to(X,B)$ together with a crepant fibration
$\pi\colon(Y,B_Y)\to((\pp^1)^\ell,B^\ell)$ to a toric log Calabi--Yau pair.
By construction, the difference $\dim X-\ell$ is bounded above in terms of $c$.
In particular, if $(F,B_F)$ is the pair induced on the general fiber, then we know that $q(K_F+B_F)\sim 0$ for some $q$ that depends only on $c$. 
Indeed, the coefficients of $B_F$ belong to a finite set $\Lambda_c$ that depends only on $c$ by Proposition~\ref{prop:finite-coeff}. 
Proceeding as in the proof of~\cite[Theorem 6.1]{FFMP22}, we conclude that we can write 
\[
q(K_X+B) \sim q\pi^*(K_{(\pp^1)^\ell} + B^\ell + \mathbf{M}_{(\pp^1)^\ell}).
\]
Here, $\mathbf{M}$ is a b-nef divisor on $(\pp^1)^{\ell}$.
Furthermore, we know that $q\mathbf{M}$
is Cartier on the model where it descends.
Since $\mathbf{M}_{(\pp^1)^\ell}\equiv 0$, we conclude that the moduli b-nef divisor is torsion. 
Since the base is rational, we conclude 
that $q\mathbf{M}$ is indeed trivial on the model where it descends.
Hence, we get 
\[
q(K_X+B) \sim q\pi^*\left(K_{(\pp^1)^\ell} + B^\ell \right) \sim 0.
\]
Thus, we conclude that $q(K_X+B)\sim 0$, where $q$ is a positive integer that depends only on $c$. We can simply set $N(c)\coloneqq q$. 
Thus, we have proved statement (i) about the index. 

Now we need to prove statement (ii) about the coregularity. By~\cite[Theorem~1.9]{MY25}, we have
\[
\coreg(X,B)=\coreg(Y,B_Y)=\coreg(F,B_F)
\leq \dim F \leq R(c),
\]
where $(F,B_F)$ is the log general fiber of $\pi$. This implies that the coregularity of $(X,B)$ is bounded in terms of $R$. 

Finally, by definition, any minimizing boundary is an $\rr$-linear combination of finitely many optimal boundaries.
Indeed, the complexity function must be minimized on a face of $\mathcal{P}(X,\Gamma)$ and every vertex of such a face is an optimal boundary. 
\end{proof}

We note that Theorem~\ref{thm:bounded-complement} and Corollary~\ref{cor:complemente-values} follow immediately from Theorem~\ref{thm:abs-complexity-complements}.
We now turn to proving that the optimal complement can be chosen 
to be invariant under any torus action on the Fano type variety.

\begin{proof}[Proof of Theorem~\ref{thm:T-equivariant-complement}]
Let $Y=\Cox(X)$ be the Cox ring of $X$.
Let $\mathfrak{m}$ be the maximal ideal of $\Cox(X)$
corresponding to the vertex of the Cox space. 
We write $\TT_0$ for the characteristic torus acting on $Y$.
On $X^{\mathrm{sm}}$, every line bundle admits a $\TT$-linearization. 
Thus, we may find $\TT_0$-invariant generators $f_1,\dots,f_k$ of $\mathfrak{m}$ that correspond to 
$\TT$-invariant divisors on $X$. 
By Lemma~\ref{lem:ideal-sums}, we can find nonnegative real numbers $b_i$ with $\sum_{i=1}^k b_i = \lct(Y;\mathfrak{m})$
such that the pair $(Y,\sum_{i=1}^k b_i\dv(f_i))$ is log canonical. We may assume that the $b_i$ are rational. 
For each $f_i$, with $i\in \{1,\dots,k\}$, we let $D_i$ be the $\TT$-invariant divisor on $X$ corresponding to $f_i$.
By Lemma~\ref{lem:CY-vs-lc}, we conclude that the pair
$(X,\sum_{i=1}^k b_i D_i)$ is of log Calabi--Yau type.
We conclude that $B\coloneqq \sum_{i=1}^k b_i D_i$ is a minimizing $\TT$-invariant divisor. Since $\TT$ is a connected group, it must fix all the divisors $D_1,\dots,D_k$.
Therefore, some vertex of the polytope $\mathcal{P}(X,B)$ corresponds to a $\TT$-invariant optimal boundary.
\end{proof}

We now turn to proving the theorem on boundedness of complements in terms of the absolute fine complexity of the Fano type variety. The proof is quite similar to that of Theorem~\ref{thm:abs-complexity-complements}, but it does require some changes. We provide the full argument for the sake of completeness.

\begin{proof}[Proof of Theorem~\ref{thm:bounded-complements}]
By passing to a small $\qq$-factorialization, we may assume that $X$ is $\qq$-factorial.
Let $(X,B)$ be a pair for which $c_f(X,B)\leq c$. 
Let $\Gamma \subset \Cl_\qq(X)$ be the saturation of the subgroup generated by the prime components of $B$, $-K_X$, and an ample divisor.
We consider the variety
\[
Y\coloneqq \Spec\left( 
\bigoplus_{D\in \Gamma}H^0(X,\oo_X(D))
\right). 
\]
By construction, the variety $Y$ is Gorenstein.
Let $\mathfrak{m}$ be the maximal ideal corresponding to the vertex of $Y$.
We let $\tau\coloneqq \lct(Y;\mathfrak{m})$.
By the proof of Theorem~\ref{thm:abs-complexity-complements}, we know that $\dim Y - \tau$ belongs to a finite set that depends only on $c$.
We let $f_1,\dots,f_k$ be homogeneous generators of $\mathfrak{m}$.
Let $D_1,\dots,D_k$ be the corresponding divisors on $X$.
Among the pairs $(Y,\sum_{i=1}^k b_i \dv(f_i))$ which are log canonical and for which $\sum_i b_i=\tau$, we choose the one that corresponds to a vertex and maximizes the number of $b_i$ equal to one.
By Lemma~\ref{lem:CY-vs-lc}, we obtain a boundary
\[
B=\sum_{i=1}^k D_i + \sum_{\alpha=1}^j \lambda_\alpha D_{k+\alpha}, 
\]
where each $\lambda_\alpha \in (0,1)$ and $(X,B)$ is log Calabi--Yau.
Let $(Y,B_Y)\rightarrow (X,B)$ be a $\qq$-factorial dlt modification. Write $\lfloor B_Y\rfloor=S_1+\dots+S_p$. 
Let $K$ be the kernel of the homomorphism
$\qq^{k+j}\rightarrow \Cl_\qq(X)$ sending $e_i$ to $[D_i]$. 
We consider the homomorphism
\[
L\colon K \rightarrow \qq^p 
\]
that sends the vector $(r_i)$ to 
\[
\left( \ord_{S_\alpha} \pi^*\left( \sum_{i=1} r_iD_i \right) \right)_{\alpha=1}^p.
\]
We argue that $L\colon K\rightarrow \qq^p$ is injective. Otherwise, we get a divisor $\Delta_Y$ on $Y$ for which $(Y,B_Y\pm \epsilon \Delta_Y)$ is log Calabi--Yau with fixed complexity. This contradicts the fact that $B$ corresponds to a vertex. Consequently, a basis of the space of relations among the $D_i$ gives rational functions whose orders along the $S_i$ are linearly independent. Then, the proof of Proposition~\ref{prop:bound-frac} implies that the functions on $Y$ corresponding to the $D_i$ are algebraically independent. Thus, we obtain 
\begin{equation}\label{eq:fractional-summands}
k+j \leq \dim X + \dim_\qq \Gamma \quad \text{ and } \quad \sum_{\alpha=1}^j (1-\lambda_\alpha) \leq \dim Y - \tau.
\end{equation}
We want to use inequality~\eqref{eq:fractional-summands} to argue that $\sum_{\alpha=1}^j \lambda_\alpha$ is bounded above. 
Indeed, after reordering, we may assume that some of the $\lambda_\alpha$ converge to $1$ from below. Then, we can apply the argument of Proposition~\ref{prop:bound-frac} to contradict the maximality of $k$. 
Thus, we may assume that the $\lambda_\alpha$ are bounded away from $1$, so the numbers of fractional components of $B$ and $B_Y$ are bounded above in terms of $c$.
We may further assume that $\sum_{\alpha=1}^j \lambda_\alpha$ is bounded above. 

In this setting, the injectivity of $L$ also allows us to apply Lemma~\ref{lem:unique-exponent}. 
The same argument as in Proposition~\ref{prop:finite-coeff} then applies to show that the coefficients of $B_Y$ belong to a finite set that depends only on $c$.
In particular, we conclude that the coefficients of $\{B_Y\}$ belong to a finite set. 
Then, the rest of the proof proceeds analogously to that of Theorem~\ref{thm:abs-complexity-complements}.
\end{proof}

To prove Theorem~\ref{thm:toric-reduction-boundary}, we will use the following lemma regarding degrees of irrationality for projective fibrations.

\begin{lemma}\label{lem:degree-irr}
Let $f\colon X \rightarrow Z$ be a projective fibration of relative dimension $R$ with a rationally connected fiber. Then we have 
\[
\operatorname{Irr}(X) \leq C(R) \operatorname{Irr}(Z). 
\]
\end{lemma} 

\begin{proof}
We run an MMP for the canonical divisor of a resolution of singularities of $X$ over $Z$. 
This MMP terminates with a Mori fiber space
$X'\rightarrow W\rightarrow Z$ over $Z$. 
By construction, we know that the generic fiber $F$ of $X'\rightarrow W$ is a terminal Fano variety over $\kk(W)$. The Fano variety has dimension $\mu\leq R$.
Therefore, $F$ admits a projective embedding of degree at most $d(R)$ over $\kk(W)$ (see~\cite[Theorem~13 and Corollary~17]{Gul20}). 
Taking a general linear projection over $\kk(W)$, we obtain a dominant rational map
\[
X'\dashrightarrow W \times \pp^\mu 
\]
of degree at most $d(R)$. Thus, we conclude that 
\[
\operatorname{Irr}(X) = \operatorname{Irr}(X') \leq d(R)\operatorname{Irr}(W)\leq d(R)C(R-\mu)\operatorname{Irr}(Z), 
\]
where the second inequality uses induction on the dimension
and the fact that the general fiber of $W\rightarrow Z$ is rationally connected.
\end{proof} 

\begin{proof}[Proof of Theorem~\ref{thm:toric-reduction-boundary}]
Let $B$ be an optimal boundary on $X$.
By Proposition~\ref{prop:dlt-mod-optimal-pair}, there exists a $\qq$-factorial dlt modification $(Z,B_Z)\rightarrow (X,B)$
and a crepant fibration 
$\pi\colon (Z,B_Z)\rightarrow ((\pp^1)^\ell,B^\ell)$ 
of relative dimension at most $R\coloneqq R(c)$.
Note that $Z$ is of Fano type (see, e.g.,~\cite[Lemma 2.23]{Mor20c}). 
By~\cite[Lemma 2.25]{MM24}, there is a crepant birational map
$(Z,B_Z)\dashrightarrow (Y,B_Y)$, which extracts only log canonical places, and a crepant fibration $(Y,B_Y)\rightarrow (\pp^\ell,\Sigma^\ell)$ of relative dimension at most $R$. 

By Lemma~\ref{lem:degree-irr}, we conclude that the degree of irrationality of $X$ is bounded in terms of $c$.
Now, let $X'\rightarrow X$ be a finite quasi-\'etale cover. 
Let $(X',B')$ be the induced log pull-back of $(X,B)$ to $X'$. 
Let $Z'$ be the normal closure of $Z$ in the function field of $X'$ 
and let $(Z',B_{Z'})$ be the pair obtained from $(Z,B_Z)$ by log pull-back. 
We obtain a commutative diagram 
\[
\xymatrix{ 
(Z',B_{Z'})\ar[d]_-{\pi'} \ar[r]^-{f} & (Z,B_Z) \ar[d]^-{\pi} \\ 
(T,B_T) \ar[r]^-{f_T} & ((\pp^1)^\ell,B^\ell) 
}
\]
where the bottom row is obtained by Stein factorization.
By construction, the finite map $(T,B_{T})\rightarrow ((\pp^1)^\ell,B^\ell)$ is ramified only along $\lfloor B^\ell \rfloor$ (see Lemma~\ref{lem:cbf-Stein}).
Indeed, the branch divisor of $f_T$ must be contained in the support of the boundary divisor $B^\ell$. 
Thus, we conclude that $T$ is a toric variety.
Note that $Z'$ is of Fano type (see, e.g.,~\cite[Lemma 2.17.(5)]{Mor24a}). 
In particular, the fibers of $Z'\rightarrow T$ are rationally connected.
Therefore, we can apply Lemma~\ref{lem:degree-irr} to conclude that $\operatorname{Irr}(Z')$ is bounded above in terms of $c$. This finishes the proof of the theorem.
\end{proof} 

We now turn to proving the statement about fundamental groups of klt Fano varieties with bounded absolute complexity. 

\begin{proof}[Proof of Theorem~\ref{thm:fundamental-groups}]
Let $B$ be a minimizing boundary on $X$.
Then there exists an optimal boundary $B^*$ on $X$ for which $\lfloor B^*\rfloor\geq \lfloor B\rfloor$. In particular, we get a surjective homomorphism 
$\pi_1^{\textup{\'et}}(X^{\mathrm{sm}}\setminus\Supp\lfloor B^*\rfloor) \rightarrow \pi_1^{\textup{\'et}}(X^{\mathrm{sm}}\setminus\Supp\lfloor B\rfloor)$. 
We may replace $B$ with $B^*$ and assume that $B$ is optimal.
Let $G$ be a finite quotient of 
$\Pi\coloneqq \pi_1^{\textup{\'et}}(X^{\mathrm{sm}}\setminus\Supp\lfloor B\rfloor)$.
Let $X'\rightarrow X$ be the induced finite cover. 
Let $(Y,B_Y)$ be the crepant birational model of $(X,B)$ given by Theorem~\ref{thm:toric-reduction-boundary}.
In particular, we have a crepant fibration $(Y,B_Y)\rightarrow (\pp^\ell,\Sigma^\ell)$ with relative dimension bounded above by $R\coloneqq R(c)$.
We let $Y'$ be the normal closure of $Y$ in the function field of $X'$.
Let $(Y',B_{Y'})$ be the log pull-back of $(Y,B_Y)$ to $Y'$.
In particular, we have a crepant projective morphism $(Y',B_{Y'})\rightarrow (\pp^\ell,\Sigma^\ell)$. 
Let $Y'\rightarrow T'\rightarrow \pp^\ell$ be the Stein factorization of $Y'\rightarrow \pp^\ell$. 
By Lemma~\ref{lem:cbf-Stein}, we conclude that $T'$ is a toric variety and so
we obtain a crepant fibration
$(Y',B_{Y'})\rightarrow (T',B_{T'})$ to a toric log Calabi--Yau pair.

On the torus of $T'$, the group $G$ acts via translations. 
Let $V'\rightarrow Y'$ be a $G$-equivariant resolution of $Y'$.
By induction on $\ell$, we argue that there exists a normal subgroup $H\leqslant G$
of index at most $i(R)$ that fixes a point of $V'$ and has abelian image in $\Aut(V')$.
If $\ell=0$, then the statement follows from~\cite[Theorem 4.2]{PS16}. If $\ell>0$, then we can restrict to the preimage $E_i'$ of $H_i\subset \pp^\ell$ under the fibration and proceed by induction on the dimension. Note that the fibers over $H_i$ are rationally connected.
By induction, a normal subgroup $\Gamma_i\leqslant G$ of index at most $i(R)$
fixes a point $e\in E_i'$ and acts on $E_i'$ as an abelian group (see~\cite[Lemma 2.7.(b)]{FZ05}). 
The point $e\in E_i'$ is fixed by $G$. 
The subgroup of $G$ fixing $E_i'$ pointwise is cyclic. Then, by looking at the representation of $G$ on $T_e V'\simeq T_e E_i' \oplus N_{E_i'/V',e}$, we conclude that $G$ admits an abelian subgroup $H$ of index at most $i(R)$ which acts on $V'$ as an abelian group.

For every finite quotient 
$\Pi\rightarrow G$, we have a normal abelian subgroup $H\leqslant G$ of index at most $J\coloneqq i(R(c))$ and an embedding $H\hookrightarrow \G_m^n$. We argue that there exists an open normal subgroup of $\Pi$ of index at most $J$ and rank at most $n$. For an open normal subgroup $N\leqslant \Pi$, we consider the quotient 
$\pi_N\colon \Pi \to \Pi/N \eqqcolon G_N$, and we define the set
\[
S_N\coloneqq \{ (g_1,\dots,g_n) \mid \text{$\pi_N(\langle g_1,\dots,g_n\rangle)\leqslant G_N$ is normal and abelian of index at most $J$}\} \subseteq \Pi^n. 
\]
Roughly speaking, the subset $S_N$ is the set of tuples in $\Pi^n$ that map to generators of a normal abelian subgroup $H_N \leqslant G_N$
of index at most $J$ and rank at most $n$. 
By the first line of this paragraph, for any open normal subgroup $N\leqslant \Pi$, the subset $S_N$ is nonempty. 
Let $N_1,\dots,N_k \leqslant \Pi$ be open normal subgroups. Then we have 
\[
S_{N_1\cap \dots \cap N_k} \subset S_{N_1}\cap \dots \cap S_{N_k} \subset \Pi^n. 
\]
We conclude that any finite intersection of sets of the form $S_N$ is nonempty. 
Since $\Pi$ is compact, we conclude that $\Pi^n$ is compact and so $\emptyset \neq \bigcap_{N\leqslant \Pi} S_N$,
where the intersection runs over all the open normal subgroups of $\Pi$.
Therefore, we can find an element $(g_1,\dots,g_n) \in \bigcap_{N \leqslant \Pi} S_N$, where the intersection runs over all the open normal subgroups.
In particular, the images of the elements $g_1,\dots,g_n$ generate a finite normal abelian subgroup of index at most $J$ in any finite quotient of $\Pi$.
We define 
\[
A \coloneqq \overline{\langle g_1,\dots,g_n\rangle} \leqslant \Pi.
\]
We argue that $A$ is an open normal abelian subgroup of $\Pi$ of rank at most $n$ and index at most $J$. 

The fact that $A$ has rank at most $n$ follows from the definition. 
Let $a_1,a_2\in A$ be two elements. Their commutator $[a_1,a_2]$ maps to the identity in any finite quotient $\Pi \rightarrow G$. 
Therefore, the commutator $[a_1,a_2]\in A$ lies in the intersection of all open normal subgroups of $\Pi$ and so $[a_1,a_2]=1$.
Hence, the group $A$ is abelian. We argue that $A$ is normal. 
As $A$ is closed, we have 
\[
A = \bigcap_{N \leqslant \Pi} AN = \bigcap_{N \leqslant \Pi} \pi_N^{-1}(\pi_N(A)),
\]
where the intersection runs over all the open normal subgroups.
Thus, we have expressed $A$ as an intersection of normal subgroups, and hence it is normal.
Finally, we argue that $A\leqslant \Pi$ has index at most $J$. 
Note that for any open normal subgroup $N\leqslant \Pi$, we have 
\[
[\Pi \colon AN]=[G_N \colon \pi_N(A)] \leq J.
\] 
Choose $N_0\leqslant \Pi$ maximizing $[\Pi\colon AN_0]$.
For any other open normal subgroup $N\leqslant \Pi$, we have $A(N\cap N_0) \subset AN$.
On the other hand, we have 
\[
[\Pi \colon A(N\cap N_0)] \geq [\Pi \colon AN_0].
\]
Therefore, we conclude that $A(N\cap N_0)=AN_0$ for every such $N\leqslant \Pi$. 
This implies that $AN_0 \subset AN$ for every such $N\leqslant \Pi$. 
Thus, we conclude that 
\[
AN_0 \leqslant \bigcap_{N\leqslant \Pi} AN = A. 
\]
Thus, we get $AN_0=A$ and hence $A\supset N_0$, giving
\[
[\Pi \colon A ] = [\Pi \colon AN_0] \leq J.
\] 
Hence, we conclude that $A\leqslant \Pi$ is a clopen normal abelian subgroup of rank at most $n$ and index at most $J$.
\end{proof} 

\section{Examples and questions}
In this section, we will collect some examples and questions for further research. 
First, we will show that even for weak Fano surfaces, the absolute complexity can
be fractional with an arbitrarily large denominator.

\begin{example}\label{ex:weak-Fano-surfaces} 
{\em 
Fix integers $m\geq 2$, $a\geq 1$, and $L\coloneqq a+1$. 
Let $P_{m,a}$ be the $3\times (2L+1)$ integral matrix with columns
\[
p_x\coloneqq(-m,-m,1), \quad
p_{u_j}\coloneqq(1,0,j), \quad \text{ and } 
p_{v_j}\coloneqq(0,1,-j)
\]
for $j\in \{0,\dots,a\}$. 
Together with the matrix
\[
A\coloneqq\begin{bmatrix}
1 & 0 & -1 \\
0 & 1 & -1 
\end{bmatrix} 
\]
the previous data define a $\G_m$-surface (see~\cite[Construction 5.2]{HHS26}).
We denote the corresponding surface by $S_{m,a}$.
By~\cite[\S 6.1]{HHS26}, we have 
\[
\Cox(S_{m,a})\simeq \frac{\kk[x,u_0,\dots,u_a,v_0,\dots,v_a]}{\left(x^m+\prod_{j=0}^a u_a + \prod_{j=0}^a v_a \right)}.
\]
We have $\Cl(S_{m,a})\simeq \zz^{2a}$. It is generated by the $U_j=(u_j=0)$ and the $V_j=(v_j=0)$.
If we set $D=(x=0)$, then we have $mD\sim \sum_{j=0}^a U_j \sim \sum_{j=0}^a V_j$.
By Theorem~\ref{thm:T-equivariant-complement}, we know that 
$S_{m,a}$ admits a $\G_m$-invariant optimal complement.
We have a rational map $S_{m,a}\dashrightarrow \pp^1$ which is a quotient for the $\G_m$-action.
The fibers are $mD$, $U\coloneqq\sum_{j=0}^a U_j, V\coloneqq\sum_{j=0}^a V_j$, 
and $F_p$ for $p\notin \{0,1,\infty\}$.
We may assume that $mD$ is the fiber over $\{0\}$, 
$U$ is the fiber over $\{1\}$, and $V$ is the fiber over $\{\infty\}$.
A $\G_m$-invariant effective divisor $B$ on $S_{m,a}$ defines a log Calabi--Yau pair 
if and only if 
\begin{equation}\label{eq:gm-equiv}
B= dD +\sum_{p\in \mathbb{A}^1}b_pF_p 
\end{equation}
where $0\leq d,b_p\leq 1$ and $d+m\sum_p b_p = m+1$.
The previous assertion follows from the canonical bundle formula for the equivariant resolution of indeterminacy of $S_{m,a}\dashrightarrow \pp^1$.
If $a>m$, then in order to minimize the complexity, one must maximize the coefficient of~\eqref{eq:gm-equiv} along the reducible fibers.
Indeed, one can check that $U+\frac{1}{m}V$
is an optimal $\G_m$-invariant boundary. 
Therefore, we get 
\[
\widehat{c}(S_{m,a})=(a+1)\left(1-\frac{1}{m}\right). 
\]
In particular, we get 
\[
\widehat{c}(S_{n,n})=n-\frac{1}{n}
\]
for every positive integer $n$. Thus, the absolute complexity of weak Fano surfaces can already have an arbitrary denominator. 
}
\end{example}

Second, we will show that the number of absolute complexities of Fano varieties in the interval $[n,n+1]$
grows at least doubly exponentially in $n$. The following example is motivated by the work of Esser, Totaro, and Wang (see~\cite[Section 5]{ETW26}).

\begin{example}\label{ex:sylvester-hypersurface}
{\em 
Set $s_0=2$ and $s_{i+1}=s_0\cdots s_i + 1$ for $i\geq 0$. 
This is Sylvester's sequence.
We set $P_n\coloneqq\prod_{i=0}^n s_i = s_n(s_n-1)$. 
By telescoping sum, we see that $\sum_{i=0}^n \frac{1}{s_i}=1-\frac{1}{P_n}$. 
For each integer $s_n \leq q \leq P_n$, we set $L_q\coloneqq\lcm(P_n,q)$ and $w_q\coloneqq\frac{L_q}{q}$.
We consider the following weighted hypersurface 
\[
X_q \coloneqq \left\{ 
\sum_{i=0}^n x_i^{s_i} + y^q + z^{L_q} 
\right\} \subset \pp\left( 
\frac{L_q}{s_0},\dots,\frac{L_q}{s_n},w_q,1 
\right). 
\] 
The ambient space and $X_q$ are well-formed (see~\cite[\S 1.1]{Ess24}).
Since $\dim X_q \geq 3$, we know that $\Cl(X_q)\simeq \zz H$ with $H=\oo_{X_q}(1)$.
Furthermore, sections of $dH$ are weighted polynomials of degree $d$. 
Adjunction gives 
\[
-K_{X_q} \sim I_q H \text{ with } I_q = 1 + \left(1-\frac{q}{P_n}\right)w_q. 
\]
We proceed to compute the optimal boundary. 
Write $Y$ and $Z$ for the hypersurfaces in $X_q$ defined by the vanishing of $y$ and $z$, respectively.
The divisor $B_q\coloneqq Z+(1-\frac{q}{P_n})Y$ is slc and anticanonical.
It is clear that $B_q$ is a vertex among boundaries with the same support. 

Since $q\geq s_n$, all variables except for $z$ have weight at least $w_q$. 
Forms of smaller degree are defined by powers of $z$.
Every prime divisor other than $Z$ has degree at least $w_q$.
Let $\Delta \in |-K_{X_q}|_\rr$ with coefficient $b$ along $Z$. Then we have
\[
|\Delta| \leq b+ \frac{I_q-b}{w_q} \leq 1 + \frac{I_q-b}{w_q} = 2 - \frac{q}{P_n} = |B_q|.
\]
We conclude that $B_q$ is an optimal boundary for $X_q$ and $\widehat{c}(X_q)=n+\frac{q}{P_n}$. 

Thus, in the interval $[n,n+1]$, we have at least $P_n-s_n+1=(s_n-1)^2>{2^2}^n$ distinct 
absolute complexities of klt Fano varieties. 
}
\end{example} 

In the next example, we show that for any rational number $q$ 
there exists a positive integer $N$ such that $N+q$ is the absolute complexity of a klt Fano variety.
This example is a modification of Example~\ref{ex:sylvester-hypersurface}.

\begin{example}\label{ex:translation}
{\em 
Let $\frac{p}{q}\in \qq \cap (0,1)$.
Let $N\geq \max\{3,q\}$.
Set $s=N-q+1$ and $a=sq+1$.
We consider the weighted hypersurface
\[
X\coloneqq\left\{ 
\sum_{i=1}^q x_i^q + \sum_{j=1}^s u_j^a + y^{pa} + z^{pqa}
\right\} 
\subset \pp(\underbrace{pa,\dots,pa}_{q-1},\underbrace{pq,\dots,pq}_{s},q,1).
\]
As the dimension of $X$ is at least three, we know that $\Cl(X)\simeq \zz H$ with $H=\oo_X(1)$.
The sections of $\oo_X(e)$ are represented by polynomials of degree $e$. 
By adjunction, we have $-K_X\sim (q-p+1)H$.
We consider two divisors $Y=(y=0)|_X \sim qH$ and $Z=(z=0)|_X\sim H$. Both are prime divisors. The sum $Y+Z$ is slc, and so the pair $(X,Y+Z)$ is log canonical. Therefore, if we set 
\[
B=Z+\left(1-\frac{p}{q}\right)Y \sim_\qq -K_X,
\]
we get that the pair $(X,B)$ is log Calabi--Yau.
Every variable except for $z$ has weight at least $q$.
Hence, if $\Delta \sim_\qq -K_X$ leads to an lc pair $(X,\Delta)$ and $b$ is the coefficient of $Z$ in $\Delta$, then we have 
\[
|\Delta| \leq b + \frac{q+1-p-b}{q} \leq 2-\frac{p}{q} = |B|. 
\]
Therefore, $B$ is a minimizing boundary.
Thus, we get $\widehat{c}(X)=\frac{p}{q}+N$.
}
\end{example} 

We conclude this article by proposing three questions for further research. The problem of describing the set of absolute complexities can be reduced to describing log canonical thresholds of maximal ideals on Gorenstein singularities (see the proof of Theorem~\ref{thm:finiteness-of-abs-comp}). Thus, describing the full spectrum below two seems achievable. The full spectrum below two is expected to be 
\[
\left\{ 
0,1,\frac{3}{2},\frac{5}{3},\frac{7}{4},\frac{11}{6}
\right\}
\]
corresponding to a smooth surface point, $cA$, $cD$, $cE_6$, $cE_7$, and $cE_8$, respectively. 
It would be interesting to understand the spectrum below three and the singularities to which its values correspond.

\begin{question}\label{quest1}
What is the full spectrum of absolute complexities below $3$? 
To which three-dimensional Gorenstein singularities do the values in the spectrum correspond? 
\end{question}

Many results for Fano type varieties extend to the setting of
Calabi--Yau type varieties. We expect the set of absolute complexities to be locally finite as well. 

\begin{question}\label{quest2}
Is the set 
\[
\mathcal{C}\coloneqq\{ \widehat{c}(X) \mid \text{$X$ is a normal variety }\} 
\]
a subset of $\qq_{\geq 0}$? Is it locally finite in the analytic topology of $\rr$? 
\end{question} 

We expect a positive answer to both questions. 
If $X$ is not of Fano type, then it is not clear that the absolute complexity is indeed a minimum or a rational number. 
The question of local finiteness is expected to be reduced to the Fano type case by taking a dlt modification and running an MMP for the fractional part of the boundary. 
However, many details must be dealt with in order to obtain a complete proof.

It is clear that Fano varieties with smaller absolute complexity are desirable to work with.
Hence, it is natural to seek birational transformations that decrease the absolute complexity.
If we start with a smooth prime Fano threefold $X_{18}$ of genus $10$, then we have $\widehat{c}(X_{18})=3$. With a single Sarkisov link, we obtain 
$X_{18}\dashrightarrow Q^3$, where $Q^3$ is a smooth quadric threefold with $\widehat{c}(Q^3)=1$. Afterwards, we can perform a second Sarkisov link $Q^3\dashrightarrow \pp^3$ to obtain three-dimensional projective space with $\widehat{c}(\pp^3)=0$. Thus, there are two Sarkisov links from $X_{18}$ that strictly decrease the absolute complexity and end with a toric variety.
This example motivates the following question.

\begin{question}\label{quest3}
Is it possible to define a Sarkisov program that minimizes the absolute complexity at each step? If so, on what kind of variety does this Sarkisov program terminate?
\end{question} 

\appendix
\section{Disclosure of AI use}
\label{appendix-A}

This project started while the author was using AI to compute the absolute complexity of some explicit Fano varieties. 
AI used the summation formula for multiplier ideals in the Cox ring of $X$ to compute the absolute complexity of a Fano threefold $X$. This was the key idea in Lemma~\ref{lem:ideal-sums}.  
All other ideas in this paper are due to the author or the cited authors. AI was used towards the end of the project for revision. The author wrote this paper entirely. AI only changed the notation and fixed typos. It did not modify the writing.

\ifshowcitekeys\else
  \bibliographystyle{habbvr}
  \bibliography{bib}
\fi

\end{document}